\documentclass{article}

\usepackage{amsmath}
\usepackage{graphicx}
\usepackage[colorlinks=true, allcolors=blue]{hyperref}
\usepackage{amsfonts,amsmath,amssymb,amsthm}
\usepackage{graphicx,xcolor}
\usepackage[margin=1in]{geometry}
\usepackage{tikz}
\usetikzlibrary{cd}
\usepackage{enumitem}
\usepackage{cleveref}

\newtheorem*{theorem*}{Theorem}
\newtheorem{theorem}{Theorem}
\newtheorem{lemma}[theorem]{Lemma}

\newtheorem{corollary}[theorem]{Corollary}

\theoremstyle{definition}
\newtheorem{definition}[theorem]{Definition}
\theoremstyle{remark}
\newtheorem{remark}[theorem]{Remark}

\newtheorem{example}[theorem]{Example}

\numberwithin{theorem}{section}

\newcommand\cF{{\mathcal F}}

\newcommand\cH{{\mathcal H}}

\newcommand\cK{{\mathcal K}}
\newcommand\cL{{\mathcal L}}
\newcommand\cM{{\mathcal M}}
\newcommand\cN{{\mathcal N}}

\newcommand\RR{{\mathbb R}}

\newcommand{\ee}{\mathbf{e}}

\newcommand{\twedge}{{\textstyle{\bigwedge}}}

\DeclareMathOperator{\im}{im}
\DeclareMathOperator{\conv}{conv}
\DeclareMathOperator{\codim}{codim}

\title{Maxwell--Cremona Liftings with Bending Moments via Homological Methods}
\author{Zoe Cooperband \and Bernd Schulze \and Ben Smith}
\date{}

\begin{document}
\maketitle

\begin{abstract}
We extend the Maxwell--Cremona correspondence from bar-joint frameworks to frames, in which the beams are rigidly connected at the joints and carry bending moments and transverse forces in addition to axial forces.
Using cellular cosheaves, we encode the equilibrium conditions of a frame in a moment cosheaf and show that its self-stresses correspond to polyhedral liftings, in which adjacent faces need not meet continuously.
The vertical gap between adjacent lifted faces along an edge is precisely the bending moment along that edge. In the special case where these differences vanish, our correspondence
reduces to the classical Maxwell--Cremona correspondence. Our homological approach applies to any $2$-dimensional cell complex
extending the frame. For the loop complex, obtained by attaching a $2$-cell
to each fundamental cycle of a spanning tree, it yields a bijection between
self-stresses and polyhedral liftings for arbitrary frames. For cell complexes with the topology of a closed orientable surface of genus $g$, the
self-stresses admitting a polyhedral lifting form a subspace of codimension
$6g$, and the obstruction to liftability is measured by the first homology of
the moment cosheaf.

\end{abstract}

\noindent \textbf{Keywords}: Maxwell--Cremona correspondence; graphic statics; bending moments; self-stress; polyhedral liftings; cellular cosheaves

\section{Introduction}

The Maxwell--Cremona correspondence has its origins in the work of
Maxwell~\cite{maxwell1864xlv,maxwell1870reciprocal} and
Cremona~\cite{cremona1872figure}, building on earlier ideas of Rankine \cite{ran}.
Their work established fundamental connections between equilibrium
stresses in planar bar-joint frameworks, reciprocal diagrams (also known as force diagrams in engineering),
and projections of spatial polyhedra. These ideas formed the foundations
of \emph{graphic statics}, in which the distribution of forces
in a structure is represented and studied geometrically.

\begin{figure}
    \centering
    \includegraphics[width=0.3\linewidth]{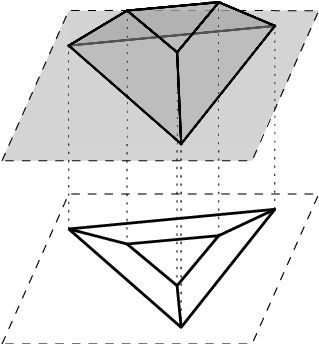}
    \hspace{1cm}
    \includegraphics[width=0.3\linewidth]{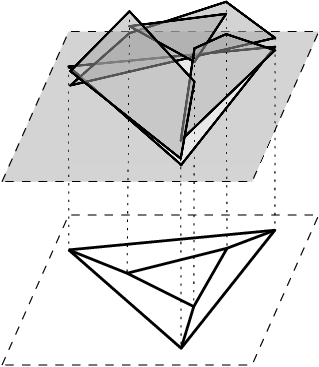}
    \caption{Left: A planar framework with a lift to a polyhedral surface, corresponding to a self-stress of the framework.
    Right: A planar frame and a discontinuous polyhedral lift, corresponding to a frame self-stress whose moments are represented by the discontinuities along edges.}
    \label{fig:desargues-lift}
\end{figure}

In particular, Maxwell showed that the vertical projection of an
appropriate polyhedron in $\RR^3$ yields a planar bar-joint framework
carrying a self-stress. The converse statement -- that a self-stressed
planar framework can be lifted vertically to a polyhedral surface in
$\RR^3$ -- was also asserted in the classical literature, and was later
established rigorously; see
Whiteley~\cite{WW82} and Crapo and Whiteley~\cite{CrWW}.
Under this correspondence, the changes in slope between adjacent lifted
faces are determined by the stress coefficients of the corresponding
edges. In structural engineering, the lifted polyhedral surface is commonly
referred to as a discrete Airy stress function polyhedron.
An example of such a polyhedral lifting is given on the left of Figure~\ref{fig:desargues-lift}.

The Maxwell--Cremona correspondence has important connections with, and applications to, geometric rigidity theory \cite{WW82,CrWW,streinu}, polyhedral combinatorics and realisation theory \cite{Au87,Sugi,richter2006realization,EadesGarvan}, and discrete and computational geometry \cite{hopcroft1992paradigm,RRS,Con03}.
For further background on liftings and their role in discrete and computational geometry, we refer the reader to \cite[Chapter 61]{handbookDCG} and \cite{WAC}.
At the same time, the correspondence has long provided engineers with a geometric method for visualising equilibrium stresses and the interaction between  internal forces and structural form,  with states of self-stress represented by  polyhedral surfaces. 
More recently, the growing interest in the design of material-efficient structures in civil engineering (such as gridshell roofs or cable net structures), together with the development of computational tools for geometric modelling and visualisation, has led to a renewed  interest in graphic statics
and its generalisations. For a modern exposition of Maxwell's geometric approach to structural mechanics and its applications in contemporary engineering, we refer the reader to  \cite{BakerMcR}.

A limitation of the classical Maxwell--Cremona correspondence is that it concerns bar-joint frameworks in which only axial forces are considered, known as  trusses in the engineering literature.
This provides an incomplete description of many engineering structures, where rigid connections allow bars to carry transverse forces and bending moments in addition to axial forces.
Such a structure is known in engineering as a \emph{frame}, whose members are referred to as \emph{beams}, to indicate that they carry shear forces and bending moments in addition to axial forces.
While bending moments are fundamental in engineering, they have been largely absent from the mathematical theory of rigidity.
Moreover, axial self-stresses are sensitive to the geometry of the framework: for an isostatic graph, a self-stress only appears at configurations with special geometry and disappears under small perturbations.
When bending moments are allowed, this ``all-or-nothing'' phenomenon is avoided: rather than disappearing under perturbation, the stress persists with a bending moment component.

Recently, there has been significant progress in incorporating bending moments into the classical Maxwell--Cremona correspondence.
Williams and McRobie~\cite{WilliamsMcRobie:2016} observed that bending
moments in planar frames correspond to discontinuities in the Airy stress
function. Deriving the beam forces as a limit of smooth stress functions, they
showed that the moment in a beam equals the vertical mismatch between the two
adjacent faces, so that the lifted surface becomes a polyhedron some of whose
faces are vertical.
McRobie and
Williams~\cite{McWi} took first steps towards extending this approach
to $3$-dimensional frames, using a discontinuous Maxwell--Rankine stress
function, a single scalar function on $\RR^3$ whose piecewise-linear form
generalises the polyhedral Airy stress function. There, bending and
torsional moments arise as products of a step discontinuity and a change in
slope of the stress function; see also \cite{McRobieI,McRobieII}.

\subsection{Our contributions}
Rather than the 
continuum stress-function methodology
employed by Williams and McRobie, we take a different approach via cellular cosheaves and their homology.
Viewing the underlying frame as a cell complex, we define a cellular cosheaf called the \emph{moment cosheaf}, whose role is to bookkeep the forces and moments within the frame.
At each beam and joint, the stalk of the moment cosheaf is the vector space of all possible force-couples, a tuple encoding the axial force, transverse force and bending moment. 
Between each incident beam-joint pair, the linear extension map describes how the force-couple in the beam propagates to the neighbouring joint.
In this model, equilibrium is encoded by the cosheaf boundary map, and so frame self-stresses arise directly as $1$-cycles of the moment cosheaf, i.e. as elements of the kernel of the boundary map $\partial_1$.
This viewpoint builds on the cosheaf-theoretic description of equilibrium conditions for forces and moments developed in \cite{Cooperband:24} and \cite{CMMS:24}. 
We note this homological approach differs from that in \cite{McRobieI,McRobieII}, where cellular homology is used to decompose the frame into structural loops and to represent their stress resultants by corresponding dual loops.

Our approach to the Maxwell--Cremona correspondence is also purely algebraic.
We extend a frame to any two-dimensional cell complex $X$ whose 1-skeleton $X^{(1)}$ is the underlying frame.
We have great flexibility in how we choose $X$: the additional 2-cells may encode additional geometric information about the configuration of the frame, or abstract algebraic and topological information about the underlying graph.
We define a polyhedral lifting of the cell complex $X$ by associating an affine function to each two-dimensional face.
When the $2$-cells are regions of the plane, this can be interpreted geometrically by lifting each 2-cell into $\RR^3$ as the graph of its corresponding affine function. 
Polyhedral liftings are exactly the $2$-chains of a cellular cosheaf, which we call the \emph{affine cosheaf}.
Our key technical insight is an algebraic relationship between polyhedral liftings of the cell complex $X$ and self-stresses on the frame $X^{(1)}$ (Lemma~\ref{lem:moment-stress-polyhedral-lift-general}). 
Our main theorems are all derived as corollaries from this key algebraic lemma for different choices of cell complex $X$ extending the frame.

As there are many ways to extend a frame to a cell complex, we would like a natural way to do this that captures all of the stress data of the underlying frame.
Inspired by the programme of McRobie \cite{McRobieI,McRobieII}, we introduce a complex we can associate to any frame called the \emph{loop complex}.
It is formed by fixing a spanning tree of the frame and gluing a $2$-cell to
each of its fundamental cycles, allowing the stalk at each 2-cell to carry information about the whole cycle.
Our first main theorem is an algebraic Maxwell--Cremona correspondence for frames (Theorem~\ref{thm:loop_complex_lift}): a bijection between self-stresses of the frame and polyhedral lifts of its loop complex.
This gives a novel description of the space of self-stresses that requires no
choice of geometric faces and applies to every frame.

We then turn our attention to the geometry of frames, specialising our algebraic results in cases where the underlying frame has well-behaved geometric properties.
When the frame is planar, the geometry
determines a natural cell complex whose $2$-cells are the
`faces' of the underlying planar graph.
Our second main theorem is a Maxwell--Cremona theorem for planar frames (Theorem~\ref{thm:moment-stress-polyhedral-lift}): the space of frame self-stresses is isomorphic to a space of polyhedral liftings of this geometric complex, up to a global affine function.
These lifts may be discontinuous across edges, and we geometrically quantify the moment in a beam as the discontinuity between its two incident faces.
An example of such a polyhedral lifting is given on the right of Figure~\ref{fig:desargues-lift}.
This makes precise, in a discrete setting, the correspondence observed by Williams and McRobie~\cite{WilliamsMcRobie:2016}: whereas they derive the relation beam by beam from continuum stress functions, we establish it globally. 
The classical Maxwell--Cremona lifting correspondence for planar bar-joint frameworks is recovered as a special case (Corollary~\ref{cor:mc}), yielding in particular a new cosheaf-theoretic proof of the classical theorem.

An advantage of our algebraic approach is that we need not restrict only to the geometry of planar frames.
We extend the correspondence to frames that arise as the $1$-skeleton of a cell decomposition of a closed orientable surface of arbitrary genus (Theorem~\ref{thm:torus}).
This yields a graphic statics theory incorporating transverse forces and bending moments for frames whose combinatorics is not restricted to the planar case, with potential applications in structural engineering
and architectural design.
In genus $g$, the liftable frame self-stresses form a subspace of codimension $6g$ in the space of all self-stresses, revealing an explicit topological obstruction to lifting:  along each of the $2g$ generating cycles of the surface, a self-stress must satisfy two force-closure conditions and one moment condition, as in the cycle conditions of Crapo and Whiteley~\cite{CrWW2} (Remark~\ref{rem:6g}).

\section{Preliminaries on cellular cosheaves}

We let
\(
B^n := \{x \in \mathbb{R}^n \mid \|x\| \le 1\}
\)
denote the standard unit ball in $\mathbb{R}^n$. Its boundary is the standard unit sphere
\(
S^{n-1} := \{x \in \mathbb{R}^n \mid \|x\| = 1\}.
\) In the following, by a \emph{$k$-ball} $B^k$ we will mean a space homeomorphic to the standard unit ball in $\mathbb{R}^k$.

\begin{definition}[CW-complex]
A \emph{(finite-dimensional) CW-complex} $X$ is a topological space  equipped with a filtration
\[
X^{(0)} \subseteq X^{(1)} \subseteq \cdots \subseteq X^{(n)} = X
\]
defined inductively as follows. For each integer $k > 0$, the $k$-skeleton $X^{(k)}$ is the result of attaching a set of $k$-balls to $X^{(k-1)}$ by gluing maps of the form 
\[
\sigma: S^{k-1} \to X^{(k-1)}.
\]
For each integer $k$, the subspace $X^{(k)}$ is called the $k$-skeleton of $X$, and the interiors of the balls $B^k$ attached to $X^{(k-1)}$ are the $k$-cells of $X$. 
A CW-complex is \emph{regular} if each cell is attached along its boundary without identifying distinct boundary points. 
We will only consider finite regular CW-complexes in this article.
\end{definition}

In a regular CW-complex, the $0$-skeleton $X^{(0)}$ is a discrete set of points. 
The $1$-skeleton $X^{(1)}$ consists of edges attached to the vertices, and a 1-dimensional CW-complex is a topological graph without loops. 
The $2$-skeleton $X^{(2)}$ consists of a discrete set of faces, where the boundary of each face is glued to a cycle of distinct edges and vertices.
We have concrete examples of regular CW-complexes in Examples~\ref{ex:bar-joint-framework} and \ref{ex:planar}.

\begin{definition}[Signed Incidence Relation] \label{def:signed-incidence-relation}
Let $X$ be a finite regular CW-complex. A \emph{signed incidence relation} on $X$ is an assignment
\[
[c:d] \in \{0, \pm 1\}
\]
for each pair of cells $c,d \in X$, satisfying the following properties:

\begin{itemize}
    \item \emph{Adjacency.} $[c:d] \neq 0$ if and only if $c \lhd d$ and $\dim c = \dim d - 1$.

    \item \emph{Edge orientation consistency.} If $e$ is a 1-cell with endpoints $u,v \lhd e$, then
    \(
    [u:e][v:e] = -1.
    \)

    \item \emph{Regularity.} For any cells $b \lhd d$ with $\dim b = \dim d - 2$, we have
    \(
    \sum_{c} [b:c][c:d] = 0,
    \)
    where the sum runs over all cells $c \lhd d$ with $\dim c = \dim d - 1$.
\end{itemize}

The signed incidence relation encodes the compatibility of local orientations across cells. Intuitively, $[c:d]=+1$ if the induced orientation of $c$ agrees with that inherited from $d$, and $[c:d]=-1$ otherwise.
\end{definition}

In general, a CW-complex is a purely abstract topological object; to give it geometry, we must assign each vertex a position in Euclidean space.

\begin{definition}
    Let $X$ be a finite regular CW-complex of dimension at most $n$.
    A \emph{realisation} of $X$ is a map $p \colon X^{(0)} \rightarrow \RR^n$ assigning coordinates to each 0-cell such that $p(u) \neq p(v)$ for all 1-cells $e \rhd u,v$.
    We call the pair $(X,p)$ a \emph{CW-complex realised in $\RR^n$}.
    To each cell $c \in X$, we associate a distinguished point $o_c \in \RR^n$ called the \emph{centroid}, defined as the barycentre of its vertices under the map $p$, i.e.,
    \begin{equation} \label{eq:centroid}
        o_c = \frac{1}{|c^{(0)}|}\sum_{v \in c^{(0)}} p(v) \in \RR^n \quad \text{ where } c^{(0)} = \{v \in X^{(0)} \; : \; v \lhd c\} \, .
    \end{equation}
\end{definition}

Our principal example of realised CW-complexes will come from rigidity theory:
\begin{example} \label{ex:bar-joint-framework}
A \emph{framework} in the plane consists of a graph $G = (V,E)$ together with a map
\(
p : V \to \mathbb{R}^2
\)
assigning to each vertex $v$ a realisation $p_v \in \mathbb{R}^2$.
By considering $G$ as an abstract 1-dimensional CW-complex, we can view frameworks $(G,p)$ as 1-dimensional CW-complexes realised in $\RR^2$.
We additionally give geometry to each edge $e = uv$ by considering it as the convex line segment between $p_u$ and $p_v$.
As such, its centroid is the centre of mass of the bar $o_e = \frac{p_u + p_v}{2}$.

We will use frameworks as models of a physical structure (e.g. a truss) consisting of rigid bars of fixed length joined at their endpoints.
A \emph{bar-joint framework} is a framework in which the joints are idealised as allowing free rotation of the incident bars.
In \Cref{sec:bending}, we will also consider \emph{frames}, in which the joints are rigidly connected to allow bending moments at vertices.
\end{example}

A common theme will be extending a framework $(G,p)$ to a 2-dimensional CW-complex $(X,p)$ realised in $\RR^2$ where $X^{(1)} = G$.
In general, there may be multiple ways to do this.
However, in the case of planar frameworks, there is always a canonical way to extend $(G,p)$ to a 2-dimensional CW-complex $(X,p)$.

\begin{example}\label{ex:planar}
Let $G$ be a 2-connected planar graph.
We can realise it as a planar framework $(G,p)$ where each edge $uv \in E$ is realised as the straight line segment joining $p_u$ and $p_v$ such that no two edges intersect in their interiors.
As $G$ is $2$-connected, this embedding further determines a finite 2-dimensional regular CW-complex $X$, whose 1-skeleton is the embedded graph, and whose 2-cells are the connected components of
\(
\mathbb{R}^2 \setminus \bigcup_{e \in E} e
\) (see for example \cite[Proposition 4.2.6]{Diestel}).
Thus $X$ is a finite regular $2$-dimensional CW-complex, together with a fixed embedding $|X| \hookrightarrow \mathbb{R}^2$.
We call such a pair $(X,p)$ a \emph{planar CW-complex}.

The embedded CW structure of $X$ induces a natural incidence relation between its cells. For a vertex $v$ and an incident edge $e$, we write $v \lhd e$ if $v$ is an endpoint of $e$; similarly, for an edge $e$ and a face $f$ we write $e \lhd f$ if $e \subset \partial f$.
Choosing an orientation of each edge and each face induces signs $[c:d] \in \{0,\pm 1\}$ for incident pairs $c \lhd d$. For an oriented edge $e$ with endpoints $u,v$, we set
\[
[u:e] =
\begin{cases}
+1 & \text{if the orientation of $e$ points towards $u$},\\
-1 & \text{if it points away from $u$},
\end{cases}
\qquad
[v:e] = -[u:e].
\]
For an edge $e$ and a face $f$, the sign $[e:f]$ is $+1$ if the orientation of $e$ agrees with the boundary orientation induced by $f$, and $-1$ otherwise.
This signed incidence relation encodes the compatibility of orientations across the cells of the framework and will later be used to formulate equilibrium conditions in terms of cellular boundary operators.
\end{example}

If $G$ is not planar, its realisation in $\RR^2$ does not canonically determine a collection of $2$-cells. 
Nevertheless, we may extend $G$ to an abstract 2-dimensional CW-complex $X$ whose 1-skeleton $X^{(1)}$ is isomorphic to $G$.
The geometry $p$ is assigned to the vertices of $X$, and we can still consider each edge $e = uv$ as the convex line segment between $p_u$ and $p_v$, but edges may now intersect non-trivially.
Unlike the planar case, the $2$-cells of $X$ need not be realised as regions of the plane and have no inherent geometry in $\RR^2$ beyond a choice of centroid.
There are many possibilities for 2-dimensional $X$ that extend $G$: we will discuss these choices further in Sections~\ref{sec:bending} and \ref{sec:geometry}.

\begin{definition}[Cellular Cosheaf]\label{def:cosheaf}
Let $X$ be a finite regular CW-complex.
A cellular cosheaf $\mathcal{K} = \mathcal{K}_X$ over $X$ consists of:
\begin{itemize}
    \item for each cell $c \in X$, a finite-dimensional vector space $\mathcal{K}_c$, called the \emph{stalk} of $\mathcal{K}$ at $c$;
    \item for each pair of incident cells $c \lhd d$ in $X$, a linear \emph{extension map}
    \(
    \mathcal{K}_{d \rhd c} : \mathcal{K}_d \to \mathcal{K}_c.\)    
\end{itemize}
\end{definition}

To extract global algebraic information from a cellular cosheaf, we associate to it a chain complex.

\begin{definition}[Cosheaf chain complex]
Let $\mathcal{K}$ be a cellular cosheaf over a finite regular CW-complex $X$.
For each integer $i$, an \emph{$i$-chain} is a choice of a vector $x_c \in \mathcal{K}_c$ for every $i$-dimensional cell $c$ of $X$. 
The space of all $i$-chains is the vector space
\[
C_i\mathcal{K} := \bigoplus_{\dim c = i} \mathcal{K}_c,
\]
that is, the direct sum of the stalks over all $i$-dimensional cells of $X$.

The \emph{boundary operator} $\partial_i : C_i\mathcal{K} \to C_{i-1}\mathcal{K}$ is defined componentwise by
\[
(\partial_i x)_c = \sum_{c \lhd d} [c:d]\;\mathcal{K}_{d \rhd c}(x_d),
\]
where the sum runs over all $i$-cells $d$ incident to the $(i-1)$-cell $c$, and $[c:d] \in \{0,\pm 1\}$ denotes the signed incidence relation.
This defines a sequence of vector spaces and linear maps
\[
\cdots \xrightarrow{\partial_{i+1}} C_i\mathcal{K} \xrightarrow{\partial_i} C_{i-1}\mathcal{K} \xrightarrow{\partial_{i-1}} \cdots,
\]
which forms a \emph{chain complex}. We denote this chain complex by $C\mathcal{K}$.
\end{definition}

Note that the regularity condition of the signed incidence relation implies that $\partial_{i-1} \circ \partial_i = 0$, so that $C\mathcal{K}$ is a well-defined chain complex. 

We now define the homology of a cellular cosheaf, which captures ``cycle configurations" modulo those arising as boundaries of higher-dimensional chains. (Intuitively, a cycle configuration is an assignment of data to the $i$-cells whose boundary vanishes, meaning that all induced contributions cancel at every $(i-1)$-cell.) We will see that, in the context of frameworks, this corresponds to global equilibrium conditions.

\begin{definition}[Cosheaf homology] \label{def:homology}
Let $\mathcal{K}$ be a cellular cosheaf over $X$. An element $x \in C_i\mathcal{K}$ is called an \emph{$i$-cycle} if $\partial_i x = 0$.
The $i$-th cosheaf homology group is defined as
\[
H_i(\mathcal{K}) := \ker(\partial_i) / \operatorname{im}(\partial_{i+1}).
\]
\end{definition}

Let us consider two basic examples of cellular cosheaves, which play a key role in the homological formulation of the Maxwell--Cremona correspondence.

Before considering the constant cosheaf, recall that the ordinary cellular chain complex of $X$ with real coefficients is given by 
\[C_i(X;\mathbb R)=\bigoplus_{\dim c=i}\mathbb R,\] with boundary maps determined by the signed incidence relation. Thus, each $i$-cell contributes one copy of $\mathbb{R}$ to $C_i(X;\mathbb R)$.
We denote the $i$-th homology of $X$ by $H_i(X;\RR)$ (or $H_i(X)$ for short; we will only work with real coefficients).

\begin{example}[Constant cosheaf]
\label{ex:constant}
Let $V$ be a finite-dimensional vector space over $\mathbb{R}$. The \emph{constant cosheaf} $\overline{V}$ over a cell complex $X$ is defined by assigning
\(\overline{V}_c := V \)
for every cell $c \in X$, and setting all extension maps the identity
\(\overline{V}_{d \rhd c} := \mathrm{id}_V\)
for every pair of incident cells $c \lhd d$.
In particular,
\(
C_i(\overline{V}) = \bigoplus_{\dim c=i} V,\)
so the cosheaf chain complex is obtained from the underlying cellular structure of $X$ by replacing each real coefficient attached to an $i$-cell with a copy of $V$. 
Thus, the homology of the constant cosheaf consists of $\dim V$ identical copies of the homology of the underlying cellular chain complex of $X$, i.e.
\begin{equation} \label{eq:constant+homology}
H_i(\overline{V}) \cong H_i(X;\RR) \otimes V \cong H_i(X)^{\oplus \dim V} \, .
\end{equation}
\end{example}

\begin{remark}\label{rem:manifold}
    In Section~\ref{sec:geometry}, the cell complexes we will consider will have the topology of $M_g$, a 2-dimensional orientable manifold of genus $g$.
    Note that $M_0 = S^2$ is the 2-sphere, $M_1$ the torus, etc.
    A cell decomposition of a manifold has the property that any edge $e$ is contained in exactly two 2-faces $f,g$.
    A manifold is orientable if for any cell decomposition $X$, there exists an orientation satisfying
    \begin{equation} \label{eq:manifold-orientation}
        [e:f] = -[e:g] \quad \text{ for all } e \lhd f,g \, .
    \end{equation}
    We will assume any CW-complex with the topology of $M_g$ is oriented in such a way that \eqref{eq:manifold-orientation} holds.
    The homology groups of these manifolds are well known to be the following:
    \[
    H_0(M_g) \cong H_2(M_g) \cong \RR \, , \quad H_1(M_g) \cong \RR^{2g} \, .
    \]
\end{remark}

\begin{figure}
    \centering
    \includegraphics[width=0.25\linewidth]{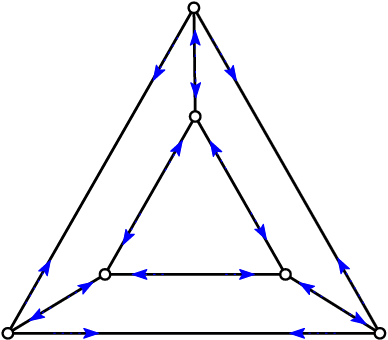}
    \caption{A framework based on the Desargues configuration in the plane. The blue arrows in the bars represent a self-stress of the framework. 
    }
    \label{fig:desargues}
\end{figure}

\begin{example}[Force cosheaf]
\label{ex:force}
Fix a  (bar-joint) framework $(X,p)$ in $\mathbb{R}^2$. The force cosheaf $\mathcal{F}$ assigns to each edge $e$ a stalk $\mathcal{F}_e = \mathbb{R}$ representing the axial force in $e$, and to each vertex $v$ a stalk $\mathcal{F}_v = \mathbb{R}^2$ representing an external force at the joint. The stalks over 2-cells are zero.

For an edge $e$ with endpoints $u,v$, both extension maps $\mathcal{F}_{e \rhd u}$ and $\mathcal{F}_{e \rhd v}$ send $1 \in \mathcal{F}_e$ to the same vector, namely
\begin{equation}\label{eq:force_extension_rewrite}
[v:e](p_v - p_u) = [u:e](p_u - p_v).
\end{equation}
(Here the sign convention is chosen so that $1 \in \mathcal{F}_e$ corresponds to compression and $-1$ to tension in the bar.)
The boundary operator $\partial : C_1 \mathcal{F} \to C_0 \mathcal{F}$ can be written as a $2|V| \times |E|$ matrix, which is known as the \emph{equilibrium matrix} in structural engineering, and as the transpose of the \emph{rigidity matrix} in geometric rigidity theory.

For a 1-chain $w \in C_1 \mathcal{F}$, the boundary is given by
\begin{equation}\label{eq:bdd_force_rewrite}
(\partial w)_v
= \sum_{v \lhd e} [v:e] \mathcal{F}_{e \rhd v}(w_e)
= \sum_{\{v \lhd e \rhd u : v \neq u\}} [v:e]^2 (p_v - p_u)\, w_e.
\end{equation}
This expression vanishes at every vertex $v$ precisely when $w$ satisfies the condition of being an \emph{equilibrium stress} (or \emph{self-stress}) of the framework. That is, at every vertex $v$ we obtain the equilibrium equation
\[
\sum_{v \lhd e \rhd u} w_e (p_v - p_u) = 0.
\]
Here $w_e(p_v-p_u)$ is the force exerted by the bar $e$ at the joint $v$. This condition expresses that the axial forces in the bars incident to $v$ balance at $v$, so that there is no net force acting at the joint.
We denote the space of self-stresses of a bar-joint framework $(X,p)$ by $S_\cF(X) := \ker(\partial_1)$.
See Figure~\ref{fig:desargues} for an example of a bar-joint framework with a self-stress.

Furthermore, note that since $\partial_0=0$, we have
\[
H_0(\mathcal{F})
 = C_0\mathcal{F}/\operatorname{im}\partial_1.
\]
The image of $\partial_1$ consists precisely of the joint force systems induced by axial forces in the bars, that is, the column space of the equilibrium matrix (or, equivalently, the row space of the rigidity matrix).
Thus $H_0(\mathcal{F})$ may be interpreted as the space of external loads modulo those that can be resolved by internal bar forces.
\end{example}

The cosheaves we study will rarely be useful in isolation, rather it is the maps between them that will give us the most information.

\begin{definition}[Cosheaf map]
    Let $\cK$ and $\cL$ be cosheaves over the same cell complex $X$.
    A cosheaf map $\phi \colon \cK \rightarrow \cL$ is a collection of linear maps $\{\phi_c \colon \cK_c \rightarrow \cL_c\}$ between stalks such that for any pair of adjacent cells $c \lhd d$, the following diagram commutes:
    \begin{equation}\label{eq:cosheaf_map_commutative}
    \begin{tikzcd}
\cK_d \arrow[r, "\phi_d"] \arrow[d, "\cK_{d\rhd c}"]
& \cL_d \arrow[d, "\cL_{d\rhd c}"] \\
\cK_c \arrow[r, "\phi_c"] &  \cL_c
    \end{tikzcd}
\end{equation}
A cosheaf map induces a map $C\phi \colon C\cK \rightarrow C\cL$  between chain complexes  by taking the direct sum of the linear maps on each stalk.
We say a cosheaf map $\phi$ is injective, surjective or an isomorphism if each of its linear maps $\phi_c$ is.
\end{definition}

\begin{example}
    The force cosheaf $\cF$ naturally injects into the constant cosheaf $\overline{\RR^2}$ as follows.
    Let $\phi \colon \cF \rightarrow \overline{\RR^2}$ be the injective cosheaf map defined at stalks as:
    \begin{itemize}
        \item at vertices, $\phi\colon \cF_v \rightarrow \overline{\RR^2}$ is the identity map,
        \item at faces, $\phi\colon \cF_f \rightarrow \overline{\RR^2}$ is the zero map,
        \item at each edge $e = uv$, we view the stalk $\cF_e$ as the one-dimensional vector subspace $\ee = \mathrm{span}(p_u - p_v)\subset \RR^2$, and the map $\phi\colon \cF_e \rightarrow \overline{\RR^2}$ as the inclusion of this subspace into $\RR^2$.
    \end{itemize}
\end{example}

\section{Maxwell--Cremona with bending moments} \label{sec:bending}

We now extend the classical bar-joint framework model by incorporating bending moments in the bars alongside axial forces. In the standard bar-joint setting in rigidity theory, only axial forces are considered and bending moments are not considered at all. To incorporate moments, we must refine the joint model. We assume that joints are rigidly connected (``welded"), so that bending moments are transmitted across vertices. Such a structure is known as a \emph{frame} in  structural engineering, a terminology we adopt in this paper (not to be confused with the notion of a frame in rigidity theory, where a framework may include zero-length bars with prescribed directions). 
Similarly, we will use the term \emph{beam} for an edge that carries transverse shear forces and bending moments, while a bar will only carry axial forces.

\subsection{Bending moments  and moment cosheaves}

We give a brief overview of bending moments and force-couples for the pure mathematician.
For a more thorough introduction, see \cite[Section 5]{mechanics-of-materials}.

A \emph{bending moment} measures the internal rotational effect induced in a beam by transverse shear forces, and thus quantifies its tendency to bend, i.e. to develop curvature. In contrast, an axial force acts along the direction of the beam and only produces tension (elongation) or compression.

To describe this along a beam, consider a single edge $e=uv$ embedded as a straight line segment from \(p_u\) to \(p_v\) in $\mathbb{R}^2$, and parametrise it by a coordinate $x \in [-L/2,L/2]$ along its length $L=\|p_u-p_v\|$ so that the origin is at the centre of the edge.
At each position $x$, we conceptually cut the beam at that point and let $S(x)$ denote the transverse shear force at that point. 
The bending moment $M(x)$ is the total rotational effect about $x$ of the forces and moments acting on the cut beam $[-L/2,x]$. Its rate of change along the beam is the shear force, so that $M(x) = M_o + \int_0^x S(t)\, dt$, where $M_o = M(0)$ denotes the bending moment at the centre $o=\frac{p_u + p_v}{2}$ of the beam.
Recall that under static equilibrium, all internal forces and bending moments on the other side of the cut are equal with opposite signs.

\begin{figure}
    \centering
    \includegraphics[width=0.4\textwidth]{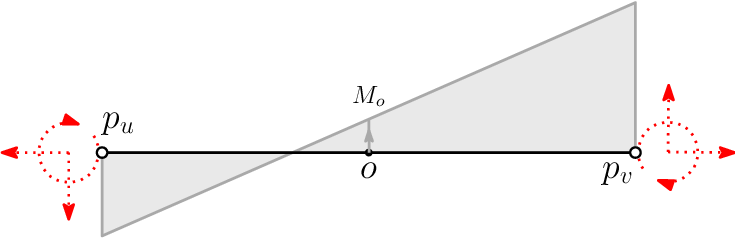}
    \caption{A frame beam carrying axial force, transverse force, and bending moment.
    The bending moment at any point in the beam is represented by the signed vertical height of the grey line, with the transverse shear force appearing as the slope.}
    \label{fig:moment_bar}
\end{figure}

We will restrict our attention to the case where the shear force is constant along the beam, i.e. \(S(x)=S\) is independent of \(x\). 
This is equivalent to external loads being applied only at joints, a standard assumption in matrix structural analysis (see for example \cite[Section 1.12]{WeaverGere}). 
In this case, the bending moment varies linearly along the beam (see Figure~\ref{fig:moment_bar}).
Hence we obtain
\[
M(x) = M_{o} + S x .
\]

Since in a frame each joint must carry both a resultant force and the associated bending moment induced by the incident beams, we encode these quantities in a single object called a \emph{force-couple}. A force-couple at a point is given by
\[
w=(M,F)\in\mathbb{R}\oplus\mathbb{R}^2,
\]
where \(F\in\mathbb{R}^2\) is the force vector and \(M\in\mathbb{R}\) is the corresponding moment about the chosen reference point.

Now, consider an edge \(e=uv\) and choose the centre of the beam, \(o=\frac{p_u+p_v}{2}\), as the reference point for the moment component of its force-couple.
Writing \(w_e=(M_{o},F_{\parallel},F_{\perp})\),  where \(M_{o}=M(0)\) denotes the bending moment at the centre of the beam, and \(F_{\parallel}\) and \(F_{\perp}\) are the axial and transverse components of the internal force transmitted through the beam, 
the moment along the edge (with the coordinate \(t\in[-L/2,L/2]\) measured from the centre) is
\begin{equation} \label{eq:moment}
M(t)=M_{o}+F_{\perp} t.    
\end{equation}

To define the moment cosheaf of a planar frame, we actually require a reference point for \emph{every} cell of the cell complex. A force-couple attached to a cell $c$ represents the resultant force and moment associated with that cell, expressed with respect to its centroid $o_c$. The moment cosheaf will describe how force-couples are transferred from higher-dimensional cells to incident lower-dimensional cells.

Unlike the force vector, which is independent of the choice of reference point, the moment depends on where it is measured. We therefore require an intrinsic description of how moments transform under changes of reference point.
To describe moments intrinsically, we use the exterior product space
$\twedge^2\mathbb{R}^2$, consisting of formal products $x\wedge y$ satisfying bilinearity and
$x\wedge y=-y\wedge x$. In two dimensions, $\twedge^2\mathbb{R}^2$ is one-dimensional and may be identified with $\mathbb{R}$. Under this identification, if a force $F=(F_x,F_y)$ is applied at a point with position vector $r=(r_x,r_y)$, its moment about the origin is 
\[
F\wedge r=F_x r_y - F_yr_x .
\]
Consequently, if a force-couple $(M,F)$ is expressed with respect to the reference point $o_d$, then expressing it instead with respect to $o_c$ gives
\begin{equation}\label{eq:moment_extension}
    (M,F)\longmapsto \bigl(M+F\wedge(o_c-o_d),\,F\bigr).
\end{equation}

\begin{definition}[Moment cosheaf]
Let $(X,p)$ be a CW-complex realised in $\mathbb{R}^2$ and for each cell $c$, let $o_c\in\mathbb R^2$ be its centroid.
The \emph{moment cosheaf} $\mathcal M$ assigns to every $t$-dimensional cell $c$, where $t\in\{0,1,2\}$, the stalk
\(
\mathcal M_c=\twedge ^2\mathbb R^2\oplus\mathbb R^2,
\)
whose elements are force-couples $(M,F)$ consisting of a moment $M$ and a force vector $F$.
For every pair of incident cells $c\triangleleft d$, the extension map
\(\mathcal M_{d\triangleright c}:\mathcal M_d\longrightarrow\mathcal M_c
\)
is given by equation \eqref{eq:moment_extension}.
\end{definition}

\medskip
\begin{remark} For an edge $e=uv$, choose coordinates so that the edge is horizontal and oriented from $u$ to $v$, with the midpoint $o_e$ as the origin, and write \(F=(F_{\parallel},F_{\perp}).\) Then \(o_u-o_e=\left(-\frac{L}{2},0\right)\) and \(o_v-o_e=\left(\frac{L}{2},0\right)\), and hence
\[
F\wedge(o_u-o_e)=\frac{L}{2}F_{\perp},
\qquad
F\wedge(o_v-o_e)=-\frac{L}{2}F_{\perp}.
\]
Therefore, applying the extension map \((M,F)\longmapsto \left(M+F\wedge(o_c-o_d),\,F\right)\) to the edge force-couple
\(w_e=(M_o,F_{\parallel},F_{\perp})
\) gives
\[
\mathcal{M}_{e\triangleright u}(w_e)
=
\begin{bmatrix}
1 & 0 & L/2\\
0 & 1 & 0\\
0 & 0 & 1
\end{bmatrix}
\begin{bmatrix}
M_o\\
F_{\parallel}\\
F_{\perp}
\end{bmatrix},
\qquad
\mathcal{M}_{e\triangleright v}(w_e)
=
\begin{bmatrix}
1 & 0 & -L/2\\
0 & 1 & 0\\
0 & 0 & 1
\end{bmatrix}
\begin{bmatrix}
M_o\\
F_{\parallel}\\
F_{\perp}
\end{bmatrix}.
\]
Note that the signs $\pm L/2$ within these extension maps arise from
changing the reference point for the moment component of the force-couple
from the centre of the edge to its two endpoints. These signs are distinct from the incidence signs $[c:d]$, which enter separately in the cosheaf boundary
operator.
\end{remark}

Recall from Example~\ref{ex:force} that self-stresses of a framework are precisely elements of the kernel of $\partial_{1,\cF}$, the boundary map of the force cosheaf.
We extend this correspondence to self-stresses of frames using the  moment cosheaf.

\begin{definition}[Self-stress]\label{def:self-stress}
Let $(X,p)$ be a CW-complex realised in $\RR^2$ and $\cM$ the moment cosheaf on $X$.
A \emph{self-stress} of the frame $(X^{(1)},p)$ is an assignment of force-couples $w \in C_1\cM$ to the edges of $X$ such that
\begin{equation} \label{eq:moment-equilibrium}
\partial(w)_v = \sum_{v \lhd e} [v : e] \cM_{e\rhd v}(w_e) = 0 \quad \text{ for all vertices } v \in X^{(0)} \, ,    
\end{equation}
i.e. $w$ is in the kernel of $\partial_1$.
We denote the space of self-stresses on the frame $X^{(1)}$ by $S_\cM(X^{(1)}):=\ker(\partial_{1})$.
\end{definition}

\begin{figure}
    \centering
    \includegraphics[width=0.5\linewidth]{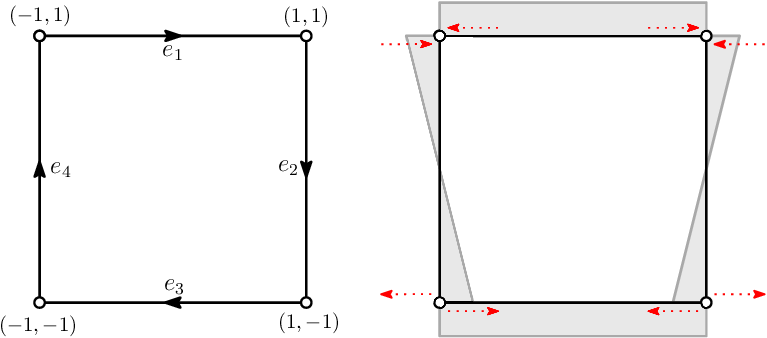}
    \caption{A planar framework and a self-stress of the corresponding frame from Example~\ref{ex:moment_stress}.}
    \label{fig:moment_stress}
\end{figure}

\begin{example} \label{ex:moment_stress}
    Consider the framework $(X,p)$ depicted in Figure~\ref{fig:moment_stress}: its orientation is given by the black arrows.
    The right-hand side depicts a self-stress $w$ of the frame.
    Explicitly, we let $w \in C_1\cM$ be the assignment of force-couples where $w_e = (M_{o_e}, F_x, F_y)$ is defined as:
    \begin{align} \label{eq:self-stress}
        w_{e_1} &= (1,1,0) & w_{e_2} &= (0,1,0) & w_{e_3} &= (-1,1,0) & w_{e_4} &= (0,1,0) \, .
    \end{align}
    Before checking that \eqref{eq:self-stress} is a self-stress, we briefly describe the physical manifestation of these force-couples.
    Each edge $e$ is assigned the same force $F = (1,0) \in \RR^2$.
    Taking orientation into account, this manifests in $e_1$ as a purely axial tension force, in $e_3$ as a purely axial compression force, and in $e_2$ and $e_4$ as purely transverse forces.
    As $e_1$ and $e_3$ have no transverse forces acting on them, their moments remain constant across the beam.
    In contrast, $e_2$ and $e_4$ have purely transverse forces acting on them, and so their moments vary linearly across the beam, despite having zero moment at the centroids.

    Consider the vertex $v$ incident to $e_1, e_2$.
    We verify that the equilibrium condition \eqref{eq:moment-equilibrium} holds here.
    The orientation implies that $[v:e_1] = +1$ and $[v:e_2] = -1$, hence
    \begin{align*}
        \partial(w)_v &= \cM_{e_1\rhd v}(w_{e_1}) - \cM_{e_2\rhd v}(w_{e_2}) \\
        &= (1 + F \wedge (o_v - o_{e_1}), 1,0) - (0 + F \wedge (o_v - o_{e_2}), 1,0) \\
        &= (1,1,0) - (1,1,0) = (0,0,0) \, .
    \end{align*}
    The equilibrium condition \eqref{eq:moment-equilibrium} holds at all other vertices by similar computations, hence $w \in S_\cM(X^{(1)})$ is a self-stress.
\end{example}

\subsection{Abstract Maxwell--Cremona liftings for frames}

The first key property of the moment cosheaf is that it is surprisingly simple, namely it is isomorphic to a constant cosheaf.

\begin{lemma}[{\cite[Lemma 162]{Cooperband:24}}] \label{lem:moment+constant+cosheaf+iso}
    Let $(X,p)$ be a CW-complex realised in $\RR^2$. 
    There is an isomorphism between the moment cosheaf $\cM$ and the constant cosheaf $\overline{\twedge^2 \RR^2 \oplus \RR^2}$.
\end{lemma}
\begin{proof}
    Recall that $p$ determines a centroid $o_c$ for each cell $c \in X$.
    We define the cosheaf map $\Phi_{-,O} \colon \cM \rightarrow \overline{\twedge^2 \RR^2 \oplus \RR^2}$ by $\Phi_{c,O}(M,F) = (M - F\wedge o_c, F)$.
    Geometrically, this map translates the force-couple to the corresponding force-couple at the origin $O$.
    This is a cosheaf map, as
    \begin{align*}
    \Phi_{c,O} \circ \cM_{d\rhd c}(M,F) &= \Phi_{c,O}(M+F \wedge (o_c -o_d), F) = (M-F \wedge o_c + F \wedge(o_c - o_d),F) = (M - F \wedge o_d, F) \\
    &= id \circ \Phi_{d,O}(M,F) \, .
    \end{align*}
    The inverse cosheaf map $\Phi_{c,O}^{-1}$ instead adds $F \wedge o_c$ to $M$ rather than subtracting it.
\end{proof}

The second key property of the moment cosheaf is that it subsumes the force cosheaf.
There is an injective map $\phi \colon \cF \rightarrow \cM$ which consists of stalk embeddings.
At vertices, $\phi_v \colon \cF_v \rightarrow 0 \oplus \RR^2 \subset \cM_v$ simply adds zero moments to nodal forces.
At edges, $\phi_e \colon \cF_e \rightarrow 0 \oplus \RR^2 \subset \cM_e$ sends $w \in \cF_e = \RR$ to the axially aligned force vector $\phi_e(w) = F_e \in \mathrm{span}(p_u - p_v) \subset \RR^2$, again with zero moment.
Over faces, we obtain the trivial embedding $\phi_f \colon \cF_f \rightarrow \cM_f$ as the force cosheaf has zero stalks over 2-cells.
To see that $\phi$ is a cosheaf map, observe that as $\phi_e(w) = F_e$ is axially aligned we have 
\begin{align*}
(\cM_{e\rhd v} \circ \phi_e)(w) &= \cM_{e\rhd v}(0,F_e) = (F_e \wedge (o_v - o_e), F_e) = (0,F_e) \\
&= \phi_v \circ \cF_{e \rhd v}(w) \, .
\end{align*}

\begin{remark} The inclusion $\phi\colon\mathcal F\hookrightarrow\mathcal M$ has an
important mechanical interpretation. A self-stress of a bar-joint framework
is a state of equilibrium supported entirely by axial forces, and hence also
determines a self-stress of the corresponding frame. The converse need not hold: a frame often admits a self-stress whose axial component alone does not satisfy equilibrium, with the resulting imbalance resolved
by shear forces and bending moments. Thus, passing from $\mathcal F$ to
$\mathcal M$ allows states of self-stress to persist beyond the special
configurations in which an axial self-stress exists. As we shall see below,
this additional freedom is reflected geometrically in the extended
Maxwell--Cremona lifting by allowing adjacent lifted faces to separate.
\end{remark}

We have refrained from saying too much about how to interpret force-couples over 2-cells.
While edges have exactly two endpoints with a clear orientation, 2-cells may contain many incident edges of any orientation.
Rather than analysing how force-couples on 2-cells impart forces onto their boundaries, we instead view a force-couple as an affine function with a view towards polyhedral liftings.

Let $A\RR^2$ denote the space of affine functions on $\RR^2$, i.e.
\[
A\RR^2 = \{\lambda_x x + \lambda_y y + \lambda_0 \colon \lambda_x,\lambda_y,\lambda_0\in \RR \} \, .
\]
As it will play a central role in what follows, we shall call the constant cosheaf $\overline{A\RR^2}$ the \emph{affine cosheaf}.
$A\RR^2$ is a three-dimensional vector space over $\RR$, and is isomorphic to the vector space $\twedge^2\RR^2 \oplus \RR^2$.
Moving from an isomorphism of vector spaces to cosheaves, we see that $\cM \cong \overline{A\RR^2}$.

\begin{lemma} \label{lem:moment+affine+isomorphism}
    Let $(X,p)$ be a CW-complex realised in $\RR^2$. 
    There is an isomorphism between the moment cosheaf $\cM$ and the affine cosheaf $\overline{A\RR^2}$ that sends a force-couple $(M,F) \in \cM_c$ to the affine function
    \[
    (M,F) \mapsto -F_y x + F_x y + (o_c \wedge F + M) \in A\RR^2 \, .
    \]
\end{lemma}
\begin{proof}
    By Lemma \ref{lem:moment+constant+cosheaf+iso}, we have that $\cM \cong \overline{\twedge^2\RR^2 \oplus \RR^2}$ via the cosheaf isomorphism $\Phi_{-,O}$.
    We show there is a chain of vector space isomorphisms
    \begin{align} \label{eq:vector+space+isos}
    \twedge^2\RR^2 \oplus \RR^2 \cong \twedge^2 \RR^3 \cong (\RR^3)^\vee \cong A\RR^2 \, ,
    \end{align}
    that give rise to a cosheaf isomorphism between the respective constant cosheaves.
    Given some inclusion $\RR^2 \hookrightarrow \RR^3$, the first isomorphism in \eqref{eq:vector+space+isos} arises from the map
    \[
    \twedge^2\RR^2 \oplus \RR^2 \rightarrow \twedge^2 \RR^3 \, , \quad (a \wedge b,x) \mapsto a \wedge b + e_z \wedge x
    \]
    where $e_z$ is a basis vector of the added dimension $\RR^3/\RR^2$.
    The second isomorphism is the map onto $(\RR^3)^\vee$, the space of linear functionals on $\RR^3$, defined as
    \[
    \twedge^2 \RR^3 \rightarrow (\RR^3)^\vee \, , \quad a \wedge b \mapsto a \wedge b \wedge - \, .
    \]
    The third isomorphism $(\RR^3)^\vee \rightarrow A\RR^2$ is given by restricting a linear function $h \in (\RR^3)^\vee$ to the affine hyperplane $\cH = \RR^2 \times \{1\}  \subset \RR^3$.

    To see how this isomorphism acts on a force-couple, let $(a\wedge b,F_x,F_y) \in \twedge^2 \RR^2 \oplus \RR^2$ be a force-couple at the cell $c$ with centroid $o_c$.
    Restricting to the pure force vector $(0,F_x,F_y)$ and writing $e_z$ for the basis vector in the $z$-coordinate direction, mapping it through $\Phi_{c,O}$ and the isomorphisms \eqref{eq:vector+space+isos} gives
    \[
    \begin{bmatrix}
        0 \\ F 
    \end{bmatrix}
    \mapsto 
    \begin{bmatrix}
        o_c \wedge F \\ F 
    \end{bmatrix}
    \mapsto (o_c \wedge F) + (e_z \wedge F) = (o_c + e_z) \wedge F \mapsto 
    \det \begin{bmatrix}
        o_{cx} & o_{cy} & 1 \\
        F_x & F_y & 0 \\
        x & y & 1
    \end{bmatrix} = -F_y x + F_x y + o_c \wedge F  \in A\RR^2 \, .
    \]
    Restricting to the pure moment $(a \wedge b,0,0)$ and mapping it through $\Phi_{c,O}$ and the isomorphisms \eqref{eq:vector+space+isos} simply returns the constant function:
    \[
    \begin{bmatrix}
        a \wedge b \\ 0 
    \end{bmatrix}
    \mapsto 
    \begin{bmatrix}
        a \wedge b \\ 0 
    \end{bmatrix}
    \mapsto a \wedge b \mapsto a \wedge b \wedge - \in A\RR^2 \, ,
    \]
    which is constant on $\cH$ as $a \wedge b \perp e_z$.
\end{proof}

A \emph{polyhedral lift} of $X$ is an element $h \in C_2 \overline{A\RR^2}$.
Algebraically, we consider a polyhedral lift as an abstract collection of affine functions, one on each 2-cell.
If $X$ is embedded in $\RR^2$, these form a (possibly discontinuous) piecewise linear function, sometimes called the \emph{Airy stress function}.
Geometrically, we can associate each affine function $h_f$ to a lifting of the 2-cell $f$ to 3-space: we explore this further in Section~\ref{sec:geometry}, in particular Remark~\ref{rem:lift-geometry}.

We now state our key algebraic lemma relating polyhedral lifts of any CW-complex $X$ realised in $\RR^2$ to self-stresses on the frame $X^{(1)}$.

\begin{lemma} \label{lem:moment-stress-polyhedral-lift-general}
    Let $(X,p)$ be a CW-complex realised in $\RR^2$.
    There is a linear map
    \[
    \phi \colon C_2 \overline{A\RR^2} \rightarrow S_\cM(X^{(1)})
    \]
    from polyhedral lifts $h$ of $X$ to self-stresses $\omega$ on the frame $X^{(1)}$, satisfying
    \[
    \codim(\im(\phi)) = 3 \dim H_1(X) \, , \quad \dim(\ker(\phi)) = 3  \dim H_2(X) \, .
    \]
    Moreover, for any $h \in C_2\overline{A\RR^2}$, the bending moment of $\phi(h)$ along an edge $e$ is given by the restriction of the affine function $\sum_{e \lhd f} [e\colon f] \cdot h_f$ to $e$.
\end{lemma}
\begin{proof}
    Let $\psi \colon \overline{A\RR^2} \rightarrow \cM$ denote (the inverse of) the cosheaf isomorphism given in Lemma~\ref{lem:moment+affine+isomorphism}, and let $\psi_i \colon C_i \overline{A\RR^2} \rightarrow  C_i\cM$ denote the induced isomorphism between their $i$-chains.
    We define $\phi = \partial_{2,\cM} \circ \psi_2$ to be the map from $C_2 \overline{A\RR^2}$ to $C_1\cM$.
    We first observe that as $\psi$ is an isomorphism, we have
    \[
    \im(\phi) = \im(\partial_{2,\cM}) \subseteq \ker(\partial_{1,\cM}) = S_\cM(X^{(1)}) \, ,
    \]
    and hence we can restrict the codomain of $\phi$ to $S_\cM(X^{(1)})$.
    It follows from Definition~\ref{def:homology} that 
    \[
    \dim \im(\phi) = \dim \im(\partial_{2,\cM}) = \dim \ker(\partial_{1,\cM}) - \dim H_1\cM = \dim(S_\cM(X^{(1)})) - \dim H_1\cM \, .
    \]
    By the isomorphism of cosheaves $\cM\cong\overline{A\RR^2}$ and Example~\ref{ex:constant}, we have
    \begin{equation} \label{eq:H_1(cM)}
    H_1(\cM) \cong H_1(X;\RR)\otimes A\RR^2.    
    \end{equation}
    Since $\dim A\RR^2=3$, it follows that $\dim H_1(\cM)=3 \dim H_1(X)$, hence $\im(\phi)$ has codimension $3 \dim H_1(X)$ inside $S_\cM(X^{(1)})$.
    
    To analyse the kernel, note that we can define $\phi = \psi_1 \circ \partial_{2,\overline{A\RR^2}}$ by traversing the diagram~\eqref{eq:cosheaf_map_commutative} the other way as $\psi$ is a cosheaf map.
    Observe that as $X$ is two-dimensional, we have $C_3 \overline{A\RR^2}=0$.
    Definition~\ref{def:homology} therefore gives
    \begin{equation} \label{eq:ker-phi}
    \ker(\phi) = \ker(\partial_{2,\overline{A\RR^2}}) = H_2(\overline{A\RR^2}) \cong H_2(X) \otimes A\RR^2  \, ,    
    \end{equation}
    with the final isomorphism coming from Example~\ref{ex:constant}.
    We immediately deduce that $\dim(\ker(\phi)) = 3 \dim H_2(X)$.

    Fix some $h \in C_2 \overline{A\RR^2}$, we now consider the moment of $\phi(h)$ over an edge $e$.
    Viewing $\phi = \psi_1 \circ \partial_{2,\overline{A\RR^2}}$, we define $\rho_e$ to be the affine function
    \[
    \rho_e = (\partial_{\overline{A\RR^2}}(h))_e = \sum_{e \lhd f} [e\colon f] \cdot h_f \in A\RR^2 \, .
    \]
    To evaluate $\rho_e$ along $e$, we choose an oriented orthonormal basis $(e_\perp,e_\parallel)$ of $\RR^2$,
    where $e_\parallel$ is parallel to $e$ and $e_\perp$ is perpendicular to
    $e$, and write coordinates with respect to this ordered basis. Then $o_e=(o_\perp,o_\parallel)$ and $F=(F_\perp,F_\parallel)$ and the geometric embedding of $e$ is
    \[
    e=\{(o_\perp,o_\parallel+t)\in\RR^2
    \mid t\in[-L/2,L/2]\},
    \]
    where $L$ is the length of $e$.
    If $(\phi(h))_e = (M,F)$ is the force-couple on $e$, then the isomorphism from Lemma \ref{lem:moment+affine+isomorphism} tells us that the affine function $\rho_e$ evaluated on $e$ is
    \begin{align*}
    \rho_e(o_{\perp},o_{\parallel} + t) &= -F_\parallel o_{\perp} + F_\perp (o_{\parallel} + t) + (o_e \wedge F + M) \\
    &= F_\perp t + F \wedge o_e + o_e \wedge F + M \\
    &= M + F_\perp t \, ,
    \end{align*}
    which agrees with the moment over $e$ as given in \eqref{eq:moment}.
\end{proof}

\subsection{The loop complex and its liftings}\label{subsec:loopcomplex}

Given a frame $G$, Lemma~\ref{lem:moment-stress-polyhedral-lift-general} gives a relationship between the stresses of $G$ and the polyhedral liftings of a 2-dimensional CW-complex $X$ with $G = X^{(1)}$. 
However, there are many choices of 2-dimensional CW-complex structure that one may place on $G$, and its stresses are agnostic to this choice.
Moreover, it is not a priori clear that there exists a complex structure that captures all of the stresses of $G$.
In this section, we introduce a natural CW-complex structure on a frame that captures all of its stresses.

\begin{definition}
    Let $G = (V,E)$ be a connected graph and let $T \subseteq E$ be a choice of spanning tree.
    For each $e \in E \setminus T$, there exists a unique cycle $C_e \subseteq T \cup \{e\}$ called the \emph{fundamental cycle} of $e$ (with respect to $T$).
    We construct a 2-dimensional regular CW-complex by attaching a 2-cell $f_e$ whose boundary agrees with $C_e$ for each $e \in E \setminus T$.
    The resulting complex $X_T$ is called the \emph{loop complex}.
\end{definition}

If $G$ has an orientation, we will assume $X_T$ inherits this orientation by setting $[e:f_e] = +1$, i.e. $f_e$ agrees with the orientation on $e$.
This along with the regularity condition from Definition~\ref{def:signed-incidence-relation} determines the signed incidence relations between all cells of $X_T$.

\begin{figure}
    \centering
    \includegraphics[width=0.8\linewidth]{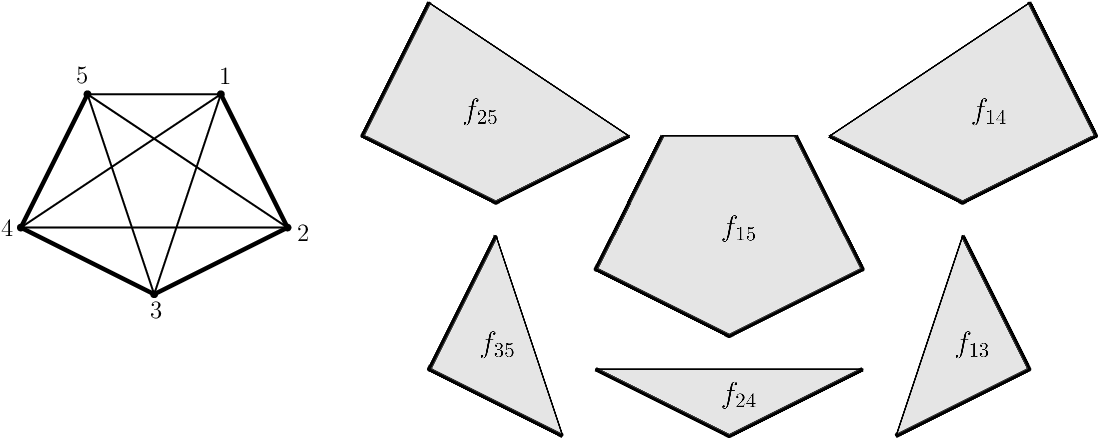}
    \caption{The loop complex of $K_5$ for the spanning tree $T = \{12,23,34,45\}$, highlighted in bold, with its six 2-cells given on the right.}
    \label{fig:loop_complex}
\end{figure}

\begin{example} \label{ex:loop_complex}
    Consider $G = K_5$, and pick the spanning tree $T = \{12,23,34,45\}$ as shown on the left of Figure~\ref{fig:loop_complex}.
    Each of the edges $e$ in $E \setminus T$ determines a 2-cell $f_e$ of $X_T$: these are shown on the right of Figure~\ref{fig:loop_complex}.
    For example, the edge $13$ has fundamental cycle $C_{13} = \{12,23,13\}$ and so its corresponding 2-cell $f_{13}$ has this fundamental cycle as its boundary.
\end{example}

\begin{remark}
    The loop complex is inspired by the programme of McRobie~\cite{McRobieI,McRobieII}, who builds a framework for graphic statics by working only with the space of loops of $G$.
    By fixing a spanning tree $T$, the fundamental cycles $C_e$ for $e \in E \setminus T$ form a basis for the space of loops of $G$.
    By assigning 2-cells to each of these loops, this allows us to assign cosheaf data to a loop as a whole, in addition to its individual edges.

    The loop complex draws on a well-developed toolkit from algebraic topology and related areas.
    For example, in geometric group theory one often studies a group by its Cayley complex. This is obtained from its Cayley graph by attaching a 2-cell for each relation in its presentation, whose boundary is the relation word considered as a cycle in the Cayley graph: see for example \cite[p. 77]{Hatcher}.
\end{remark}

The key insight in using the loop complex is that it is contractible, and hence has trivial first and second homology groups.

\begin{lemma} \label{lem:loop-complex-contractible}
    Let $G = (V,E)$ be a connected graph and $T \subseteq E$ a spanning tree of $G$.
    The loop complex $X_T$ is contractible, and hence
    \[
    H_1(X_T;\RR) = H_2(X_T;\RR) = 0 \, .
    \]
\end{lemma}
\begin{proof}
    The contraction map $X_T \to X_T/T$ that contracts $T$ to a point is well-known to be a homotopy equivalence \cite[Proposition 0.17]{Hatcher}.
    The resulting space $X_T/T$ is a wedge of discs, specifically 2-balls all attached at the common point that $T$ was contracted to.
    This is contractible, and hence $X_T$ is also contractible.
    The result follows from contractible complexes having trivial $i$-th homology group for all $i >0$ \cite[Corollary 2.11]{Hatcher}.
\end{proof}

\begin{theorem} \label{thm:loop_complex_lift}
    Let $(G,p)$ be a frame realised in $\RR^2$ where $G = (V,E)$ is a connected graph.
    Let $T \subseteq E$ be a spanning tree of $G$.
    Then there is a bijection between self-stresses $\omega \in S_\cM(G)$ on $G$ and polyhedral lifts $h$ of the loop complex $X_T$.
    Moreover, the bending moment of $\omega$ along an edge $e$ is the evaluation of the affine function
    \[
    h_{f_e} \in A\RR^2 \quad \text{ if } e \in E \setminus T, \quad \text{ or } \quad
        \sum_{\substack{e' \in E \setminus T\\ e \in C_{e'}}} [e : f_{e'}] h_{f_{e'}} \in A\RR^2 \quad \text{ if } e \in T
    \]
    along the edge $e$.
\end{theorem}
\begin{proof}
    By Lemma \ref{lem:loop-complex-contractible}, the loop complex $X_T$ has zero first and second homology.
    Hence the map $\phi$ from Lemma~\ref{lem:moment-stress-polyhedral-lift-general} is a bijection.
    For the moment statement, Lemma~\ref{lem:moment-stress-polyhedral-lift-general} gives the bending moment along $e$ as the
    restriction of $\sum_{e \triangleleft f} [e:f]\, h_f$ to $e$. The $2$-cells
    containing $e$ are the $f_{e'}$ with $e \in C_{e'}$, which gives the formula
    for $e \in T$. If $e \in E \setminus T$, the only such cell is $f_e$, since
    $C_{e'} \subseteq T \cup \{e'\}$ for every $e'$, and $[e : f_e] = +1$.
\end{proof}

\begin{figure}
    \centering
    \includegraphics[width=0.2\linewidth]{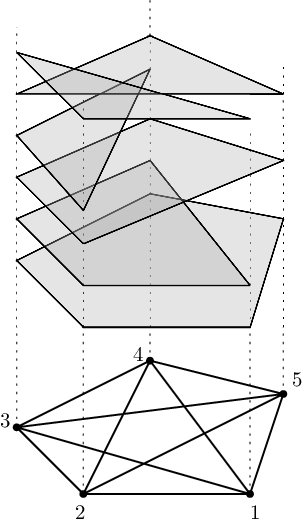}
    \caption{A schematic of a polyhedral lift of the loop complex of $K_5$ from Figure~\ref{fig:loop_complex}.}
    \label{fig:loop_complex_lift}
\end{figure}

\begin{example} \label{ex:loop_complex_lift}
Recall $G = K_5$ with spanning tree $T=\{12,23,34,45\}$, and its loop complex $X_T$ from Example~\ref{ex:loop_complex}.
A visual depiction of a polyhedral lift $h$ of the loop complex $X_T$ is given in Figure~\ref{fig:loop_complex_lift}, where the abstract 2-cell $f_e$ is lifted into 3-space by the affine function $h_{f_e}$.
Theorem~\ref{thm:loop_complex_lift} gives that there is a bijection between these polyhedral lifts and self-stresses on $G$.
The bending moment of the corresponding self-stress $\omega$ is straightforward to calculate on an edge $e$ not in $T$: it is simply the evaluation of the affine function $h_{f_e}$.
For edges in $T$, we must take a sum (up to orientation) of the affine functions on faces containing the edge.
\end{example}

\begin{remark}
    We emphasise that the loop complex is a canonical construction, in that it can be defined for any connected graph.
    However, the loop complex itself is dependent on the choice of spanning tree: different trees will lead to different complexes.
    Theorem~\ref{thm:loop_complex_lift} holds for any choice of spanning tree, the only difference will be the explicit map giving the bijection between the self-stresses and the polyhedral lifts of the loop complex.
\end{remark}

\section{Geometric Maxwell--Cremona liftings for frames} \label{sec:geometry}

In this section, we specialise Lemma~\ref{lem:moment-stress-polyhedral-lift-general} from an abstract algebraic statement to geometric Maxwell--Cremona theorems where the underlying CW-complex has well-behaved topology.
We first focus on the case of planar frames where a natural CW-complex structure is given by the frame geometry, recovering the classical Maxwell--Cremona theorem as a corollary.
We then generalise to frames arising from cell decompositions of higher genus surfaces.

\subsection{Maxwell--Cremona liftings for planar frames}

Recall the notion of a planar CW-complex $(X,p)$ from Example~\ref{ex:planar}.
In the following, when we say that a planar cell complex $X$
has \emph{spherical topology} we mean that the planar realisation is regarded as a cell decomposition of $S^2$, with the unbounded region of the planar drawing treated as the outer $2$-cell, or equivalently by adjoining the point at infinity. Consequently, from Remark~\ref{rem:manifold} we have
\begin{equation} \label{eq:sphere+hom}
    H_1(X;\RR)=0,
\qquad
H_2(X;\RR)\cong\RR.
\end{equation}
These two facts will respectively give existence of the lift and uniqueness up to the addition of a global affine function.
Moreover, any edge $e$ is contained in exactly two faces $f,g$ with opposite orientation: this will give the bending moment over an edge a particularly simple form.

\begin{theorem}[\cite{WilliamsMcRobie:2016},\cite{Cooperband:24}] \label{thm:moment-stress-polyhedral-lift}
    Let $(X,p)$ be a planar CW-complex realised in $\RR^2$ with the spherical topology. 
    There is a bijection between self-stresses $\omega \in S_\cM(X^{(1)})$ on the frame $X^{(1)}$ and polyhedral lifts $h$ of $X$ up to a global affine function.
    Moreover, the bending moment along an edge $e \lhd f,g$ with $[e:f] = -[e:g] = 1$ is given by the restriction of the affine function $h_f - h_g$ to $e$.
\end{theorem}
\begin{proof}
    Combining \eqref{eq:sphere+hom} and Lemma~\ref{lem:moment-stress-polyhedral-lift-general} gives that the map $\phi \colon C_2\overline{A\RR^2} \rightarrow S_\cM(X^{(1)})$ is surjective with a three-dimensional kernel.
    Moreover, for each $h \in C_2 \overline{A\RR^2}$, the bending moment of $\phi(h)$ over an edge $e \lhd f,g$ is
    \[
    \partial_{\overline{A\RR^2}}(h)_e = [e:f] h_f + [e:g]h_g = h_f - h_g \in A\RR^2 \, .
    \]
    It remains to show that $\phi(h) = \phi(h')$ if and only if $h - h'$ is a global affine function.
    This is equivalent to showing $\ker(\phi)$ is equal to the space of global affine functions.
    Let $\gamma \in C_2\overline{A\RR^2}$ be a global affine function, i.e., $\gamma_f$ is the same function for every 2-cell $f$ of $X$.
    Over any edge $e \lhd f,g$, we have $\partial_{\overline{A\RR^2}}(\gamma)_e = \gamma_f - \gamma_g = 0$, hence $\gamma \in \ker(\partial_{2,\overline{A\RR^2}})$.
    By \eqref{eq:ker-phi}, we have $\ker(\phi) = \ker(\partial_{2,\overline{A\RR^2}})$ and so the space of global affine functions is contained in $\ker(\phi)$.
    As both have dimension three, they are equal.
\end{proof}

From Theorem~\ref{thm:moment-stress-polyhedral-lift} we can easily obtain the classical Maxwell--Cremona correspondence.
We say $h$ is a \emph{continuous polyhedral lift} if for each edge $e \lhd f,g$ and $p \in e$, we have $h_f(p) = h_g(p)$.

\begin{corollary}[Maxwell--Cremona] \label{cor:mc}
Let $(X,p)$ be a planar CW-complex realised in $\RR^2$ with spherical topology. There is a
bijection between self-stresses $\omega \in S_\cF(X^{(1)})$ of the bar-joint framework $X^{(1)}$ and
continuous polyhedral lifts of $X$, up to a global affine function.
\end{corollary}
\begin{proof}
Under the inclusion $\phi\colon\cF\hookrightarrow\cM$, a bar-joint
self-stress determines a frame self-stress whose bending-moment
function vanishes along every edge. By
Theorem~\ref{thm:moment-stress-polyhedral-lift}, the corresponding
polyhedral lift therefore satisfies
\[
(h_f-h_g)|_e=0
\]
for every edge $e\lhd f,g$. Hence $h_f|_e=h_g|_e$ for every pair of
adjacent faces, so the polyhedral lift is continuous.

For the converse, suppose that $h$ is a continuous polyhedral lift. Then, for every edge $e\lhd f,g$, we have $(h_f-h_g)|_e=0$. By Theorem~\ref{thm:moment-stress-polyhedral-lift}, this is the bending-moment function of the corresponding frame self-stress. Writing the force-couple on $e$ as $\omega_e=(M_o,F_\parallel,F_\perp)$, Equation~\eqref{eq:moment} gives
\[
M(t)=M_o+F_\perp t, \qquad t\in[-L/2,L/2].
\]
Since this affine function vanishes identically along the edge $e$, we have $M_o=F_\perp=0$. Thus, on every edge the bending moment vanishes, and the force is purely axial. Hence the frame self-stress lies in the image of $\phi\colon\cF\hookrightarrow\cM$, and therefore determines a bar-joint self-stress.
\end{proof}

\begin{remark}\label{rem:lift-geometry}
    The polyhedral lifts of a planar CW-complex $X$ have an important geometric interpretation.
    By its construction, the 2-cells of $X$ are (possibly non-convex) 2-dimensional polyhedra.
    As such, we can consider the affine function $h_f \in A\RR^2$ as a lifting of the 2-cell $f$ to 3-space:
    \[
        h_f(f) := \{(p, h_f(p)) \in \RR^2 \times \RR \; \colon \; p \in f\} \subseteq \RR^3 \, .
    \]
    Ranging over all $2$-cells gives $h(X) := \{h_f(f)  \colon \; f \text{ $2$-cell}\}$, a lifting of $X$ into 3-space realised as a collection of polyhedra.
    If $h$ is a continuous polyhedral lift, then these polyhedra agree along edges and create a continuous polyhedral surface in 3-space.
\end{remark}

\begin{example}
    Recall the Desargues configuration from Figure~\ref{fig:desargues}.
    This is a planar framework and so its two-dimensional regions give it the structure of a planar CW-complex $(X,p)$.
    On the left of Figure~\ref{fig:desargues-lift} is a continuous polyhedral lift of $(X,p)$.
    Corollary~\ref{cor:mc} tells us that this lift corresponds to a self-stress $\omega \in S_\cF(X^{(1)})$ of the bar-joint framework $(X^{(1)},p)$.
    In fact, it can be computed that $\omega$ is the self-stress in Figure~\ref{fig:desargues}, with the stress coefficient of each edge determined by the difference in slopes of the adjacent lifted faces in the direction perpendicular to the edge (see also \cite{BorStr,BakerMcR}).

    In contrast, consider the planar CW-complex $(X,q)$ on the right of Figure~\ref{fig:desargues-lift}.
    The underlying framework $(X^{(1)},q)$ arises as a perturbation of the Desargues configuration and can be shown to have no non-zero self-stresses, i.e. $S_\cF(X^{(1)}) = \{0\}$ (see e.g. \cite{WhiteWhiteley83}).
    Corollary~\ref{cor:mc} implies that $(X,q)$ has no continuous polyhedral lifts.
    However, we can consider arbitrary polyhedral lifts: one such lift is displayed in Figure~\ref{fig:desargues-lift}.
    By Theorem~\ref{thm:moment-stress-polyhedral-lift}, this corresponds to a self-stress $\omega \in S_\cM(X^{(1)})$ of the frame, where each beam has not only axial forces acting upon it but also transverse forces and moments.
\end{example}

\begin{figure}
    \centering
    \includegraphics[width=0.3\linewidth]{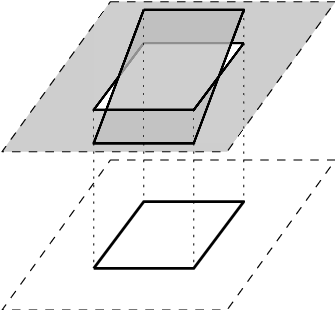}
    \caption{The polyhedral lift corresponding to the self-stress from Example~\ref{ex:moment_stress}, depicted in Figure~\ref{fig:moment_stress}.}
    \label{fig:moment_stress_lift}
\end{figure}

\begin{example}\label{ex:moment_stress_lift}
    Recall the self-stress $w$ of the frame $(X,p)$ introduced in Example~\ref{ex:moment_stress}.
    As this is a planar framework, we can extend $X$ to a two-dimensional CW-complex by including the inner square face $f$ and the outer face $g$ as 2-cells.
    By Theorem~\ref{thm:moment-stress-polyhedral-lift}, up to a global affine function there is a unique polyhedral lift of $X$ corresponding to the self-stress $w \in S_\cM(X^{(1)})$.
    We can make this lift truly unique by assuming the affine function on the outer face $g$ is $h_g = 0$.
    We claim that the corresponding polyhedral lift has $h_f := y \in A\RR^2$, as depicted in Figure~\ref{fig:moment_stress_lift}.
    
    The difference $h_f - h_g = y$ along the 1-cells of $X$ should correspond to the self-stress $w \in S_\cM(X^{(1)})$.
    By the isomorphism $\cM \cong \overline{A\RR^2}$ in Lemma~\ref{lem:moment+affine+isomorphism}, this affine function corresponds to the force-couple:
    \begin{equation} \label{eq:lift-stress-bijection}
    y \mapsto (M, 1, 0) \in \twedge^2\RR^2 \oplus \RR^2 \text{ where } M = (1,0) \wedge o_c \, .    
    \end{equation}
    By \eqref{eq:self-stress}, the self-stress $w$ assigned the same force $F=(1,0)$ to each edge $e$.
    Moreover, we can verify that the moment at the centroid of each edge agrees with the moment in \eqref{eq:lift-stress-bijection}:
    \begin{align*}
    M(o_{e_1}) &= (1,0) \wedge (0,1) = 1 &  M(o_{e_2}) &= (1,0) \wedge (1,0) = 0 \\
    M(o_{e_3}) &= (1,0) \wedge (0,-1) = -1 & M(o_{e_4}) &= (1,0) \wedge (-1,0) = 0    
    \end{align*}
\end{example}

\subsection{Maxwell--Cremona liftings for higher-genus frames}

We now extend our Maxwell--Cremona liftings to frames arising as 1-skeleta of cell decompositions of higher genus orientable surfaces.
We say that $X$ has the topology of a closed orientable surface $M_g$ of genus $g$ if $X$ is (homeomorphic to) a cell decomposition of $M_g$.

\begin{theorem}\label{thm:torus}
    Let $(X,p)$ be a CW-complex realised in $\RR^2$ with the topology of $M_g$.
    There is a codimension $6g$ subspace $S' \subset S_\cM(X^{(1)})$ whose elements are in bijection with polyhedral lifts $h$ of $X$ up to a global affine function.
    Moreover, the bending moment along an edge $e \lhd f,g$ with $[e:f] = -[e:g] = 1$ is given by the restriction of the affine function $h_f - h_g$ to $e$.
\end{theorem}

\begin{proof}
Recall from Remark \ref{rem:manifold} that $H_1(X) \cong \RR^{2g}$ and $H_2(X) \cong \RR$.
Let $S' = \im(\phi)$ where $\phi \colon C_2 \overline{A\RR^2} \rightarrow S_\cM(X^{(1)})$ is the map from Lemma~\ref{lem:moment-stress-polyhedral-lift-general}: it follows that $S'$ has codimension $6g$.
The remainder of the claims follow identically to Theorem~\ref{thm:moment-stress-polyhedral-lift}.
\end{proof}

\begin{figure}[htp]
    \centering
    \includegraphics[width=0.35\linewidth]{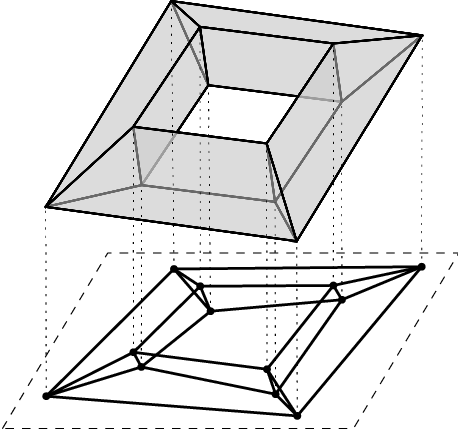} \qquad
    \includegraphics[width=0.35\linewidth]{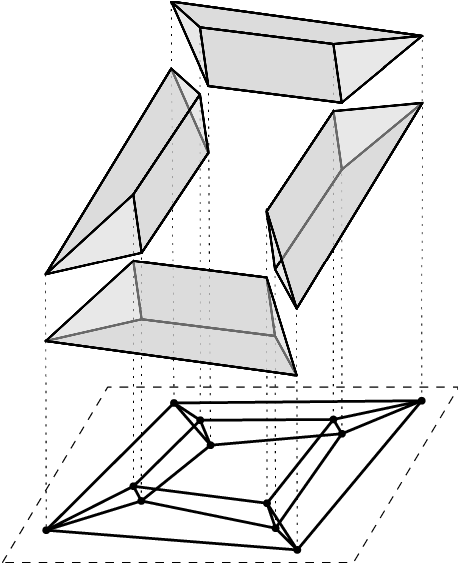}
    \caption{Two polyhedral lifts of a toroidal frame.
    Left: a continuous polyhedral lift corresponding to a purely axial self-stress.
    Right: a discontinuous polyhedral lift corresponding to a frame self-stress.}
    \label{fig:toroidal_lift}
\end{figure}

\begin{example}\label{ex:toroidal lift}
    Remark~\ref{rem:lift-geometry} gave a geometric interpretation of polyhedral lifts in the planar case.
    While this is not always true in the non-planar case, we can give a geometric interpretation if $(X,p)$ is  sufficiently well-behaved.
    Consider some 2-cell $f$.
    Suppose that the union of the 1-cells $e \lhd f$, realised in $\RR^2$ as convex line segments, is homeomorphic to $S^1$ in $\RR^2$, i.e.
    \begin{equation} \label{eq:boundary-S1}
        \bigcup_{\substack{e \lhd f\\e = uv}} \conv(p_u,p_v) \cong S^1 \subset \RR^2 \, .
    \end{equation}
    Then this set bounds a unique two-dimensional polyhedral region $P_f \subseteq \RR^2$ that we can consider as a geometric realisation of $f$.
    In this case, we can consider the affine function $h_f \in A\RR^2$ as a lifting of $P_f$ to 3-space:
    \[
        h_f(P_f) := \{(p, h_f(p)) \in \RR^2 \times \RR \; \colon \; p \in P_f\} \subseteq \RR^3 \, .
    \]
    If every 2-cell $f$ satisfies \eqref{eq:boundary-S1}, then each has a unique polyhedral region $P_f$ associated to it that we can lift into 3-space.

    An example of this is given in Figure~\ref{fig:toroidal_lift}.
    The CW-complex $X$ has the topology of $M_1$, the torus.
    Moreover, the realisation $p$ satisfies \eqref{eq:boundary-S1} and so each abstract 2-cell can be associated with a 2-dimensional polyhedron in $\RR^2$.
    The left figure depicts a continuous polyhedral lift, corresponding to a purely axial self-stress, that results in a polyhedral surface in $\RR^3$ that retains the topology of $M_1$.
    The right figure depicts a discontinuous polyhedral lift corresponding to a frame self-stress.
    The discontinuities between the four lifted `prisms' give rise to non-zero moments in the corresponding triangles in the frame.

    We can use Theorem~\ref{thm:torus} to compute the dimension of the self-stress space $S_\cM(X^{(1)})$.
    As $X$ has twelve 2-faces, we have 
    \[
    \dim(C_2\overline{A\RR^2}) = 12\cdot \dim(A\RR^2) = 36 \, ,
    \]
    i.e., the space of polyhedral lifts has 36 dimensions.
    Counting up to global affine function reduces this by three to 33.
    Theorem~\ref{thm:torus} now tells us that this forms a codimension $6$ subspace of $S_\cM(X^{(1)})$, and hence $\dim(S_\cM(X^{(1)})) = 39$.
\end{example}

\begin{remark}
    Higher-genus polyhedral liftings for bar-joint frameworks were considered from a homological perspective in \cite{CoGhHa}.
    Theorem~\ref{thm:torus} extends this viewpoint to frames, incorporating transverse forces and bending moments in addition to axial forces.
\end{remark}

\begin{figure}
    \centering
    \includegraphics[width=0.4\linewidth]{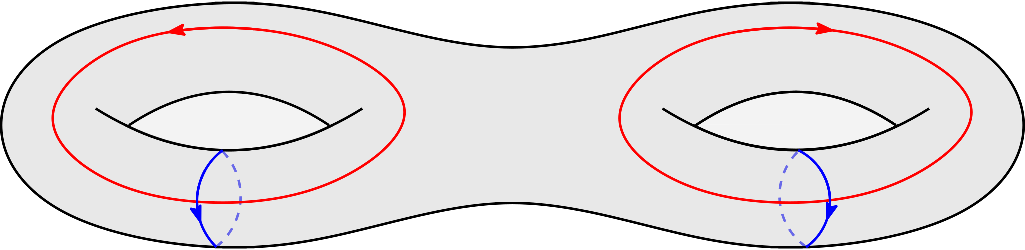}
    \caption{The genus 2 orientable surface $M_2$. Its first homology group has $2\cdot2 = 4$ generating cycles, depicted in the schematic above.}
    \label{fig:2-torus}
\end{figure}

\begin{remark}\label{rem:6g}
The codimension $6g$ in Theorem~\ref{thm:torus} has a geometric interpretation in terms of the
cycle conditions for 
polyhedral liftings described by
Crapo and Whiteley in the unpublished manuscript \cite{CrWW2}.   A closed orientable surface $M_g$ has
$2g$ generators of first homology (see Figure~\ref{fig:2-torus} for an example). For a given self-stress, their construction imposes,
along each of a set of $2g$ generating cycles, two scalar vector-closure conditions and one additional scalar moment condition for the existence of a polyhedral lifting. Thus, there are \[
(2+1)(2g)=6g
\] scalar conditions in total.

In our cosheaf formulation, these conditions are packaged into the requirement that a frame self-stress $\omega$ represents the zero
class in $H_1(\cM)$.
From \eqref{eq:H_1(cM)}, we have
\[
H_1(\cM)
\cong
H_1(M_g;\RR)\otimes A\RR^2
\cong
H_1(M_g;\RR)\otimes
\bigl(\twedge^2\RR^2\oplus\RR^2\bigr).
\]
So after choosing a basis of the $2g$-dimensional space
$H_1(M_g;\RR)$, the homology class
$[\omega]\in H_1(\cM)$ of a given self-stress $\omega$ can be expressed
by one force-couple component in
$\twedge^2\RR^2\oplus\RR^2$
for each basis cycle. The self-stress admits a polyhedral lifting precisely when all of these components vanish.

For each basis cycle, the vanishing of the $\RR^2$ component gives the two vector-closure conditions, while the vanishing of the  $\twedge^2\RR^2$ component gives the scalar moment condition.
\end{remark}

\begin{remark}
Theorem~\ref{thm:torus} applies to non-planar frames such as $K_5$, which can be realised as the
$1$-skeleton of a regular cell decomposition of the torus with five
quadrilateral faces. In general, however, whether every $2$-connected graph
admits a closed $2$-cell embedding in some closed orientable surface is a
long-standing open conjecture \cite{Jaeger}. The loop complex of Section~\ref{subsec:loopcomplex} sidesteps this
question, as it applies to every connected graph.
\end{remark}

\section{Further work}

\paragraph{Reciprocal diagrams for frames.}

A natural question is whether the cosheaf approach to reciprocal
diagrams \cite{CoGh,CoGhHa} can be extended to frames.
For bar-joint frameworks,
the force cosheaf is a proper subcosheaf of the constant cosheaf $\overline{\RR^2}$,
giving the short exact sequence
\begin{equation} \label{eq:reciprocal+ses}
0\longrightarrow\cF\longrightarrow\overline{\RR^2}
\longrightarrow\overline{\RR^2}/\cF\longrightarrow0,    
\end{equation}
from which the reciprocal construction arises. A direct analogue for
frames is not available: by Lemma~\ref{lem:moment+affine+isomorphism},
\[
\cM\cong\overline{\twedge^2\RR^2\oplus\RR^2},
\]
so the moment cosheaf is already isomorphic to the constant cosheaf on the full force-couple space, and
the corresponding quotient is zero. Thus a construction of reciprocal diagrams for frames would require retaining only part of the force-couple data.
A possible candidate for this is the \emph{anchored cosheaf}, introduced in \cite{CMMS:24}.
This is the cosheaf quotient $\cN = \cM/\cF$ fitting into the short exact sequence
\[
0\longrightarrow\cF\longrightarrow\cM\longrightarrow\cN\longrightarrow0,
\]
which can be seen as the moment analogue of \eqref{eq:reciprocal+ses}.
In the anchored cosheaf, beams carry shear forces and bending moments but no axial forces, while joints carry bending moments but no other forces.
There is also potential in using more refined homological tools such as spectral sequences.

A further question concerns positive genus. For ordinary bar-joint
frameworks whose underlying cell complexes have positive genus, a cosheaf theory of reciprocal diagrams was developed in~\cite{CoGhHa}, while Crapo and
Whiteley~\cite{CrWW2} identified $4g$ global compatibility conditions
for the corresponding reciprocal diagrams in genus $g$. The $4g$ conditions concern the closure of the force data around the
$2g$ generators of first homology, suggesting a distinction between
the global conditions governing reciprocal diagrams and those governing
the frame liftings considered here. It would be interesting to
make this relationship precise within the cosheaf setting.

\paragraph{Higher-dimensional frames.}
Another natural direction is to consider higher-dimensional analogues of polyhedral liftings. The force-couple description extends naturally to $\RR^d$, with force-couples taking values in
$\twedge^2\RR^d\oplus\RR^d$, where $\twedge^2\RR^d$ is the space of moments and has dimension $\binom{d}{2}$. However, the interpretation in terms of polyhedral liftings seems to be special to dimension 2. Note that $$\dim\bigl(\twedge^2\RR^d\oplus\RR^d\bigr)
    = \binom{d}{2}+d
    = \frac{d(d+1)}{2},$$ whereas  the space $A\RR^d$ of affine functions on $\RR^d$ has dimension $d+1$. These dimensions agree for $d=2$, giving the vector-space identification
\[
    \twedge^2\RR^2\oplus\RR^2\cong A\RR^2
\] used in the proof of Lemma~\ref{lem:moment+affine+isomorphism}, but they differ for dimensions $d>2$. 
Algebraically, this is no obstacle. A force-couple $(M, F)$ determines its
moment field $x \mapsto M + F \wedge x$, which records the moment about each
point $x \in \RR^d$; for $d = 2$ these are exactly the affine functions $A\RR^2$. If each $2$-cell carries a moment field instead of an affine
function, the arguments of Section~\ref{sec:bending}, including the loop complex, should
carry over. 
 We note that higher-dimensional analogues of
Maxwell--Cremona liftings for ordinary self-stressed frameworks were recently
developed in~\cite{KaMoMuSc} using ``differential liftings''. It would be
interesting to determine whether this approach can be extended to
frames, and what geometric object should play the role of a
lifting for higher-dimensional force-couples.

\paragraph{Periodicity and point group symmetry.}
Periodic frameworks provide another interesting direction for future work. Although a periodic framework in $\RR^2$ may be represented by a finite framework on a flat torus, this setting is distinct from the genus $1$ case considered above. In the latter, $X$ is regarded abstractly as a
cell decomposition of the torus, with framework geometry realised in
$\RR^2$, whereas a periodic framework carries the additional geometric
data of a period lattice. In particular, the two generators of first homology are associated with the two translation vectors of the lattice, so that global compatibility conditions around these cycles interact with the lattice geometry.

Borcea and Streinu~\cite{BorStr} developed a periodic
Maxwell--Cremona correspondence in which the period lattice is allowed
to deform. They observe that working on a fixed torus is too restrictive for this correspondence, and their notion of periodic self-stress incorporates additional conditions associated with
variations of the period lattice.
It would be interesting to understand this correspondence
from the cosheaf perspective developed here, and in particular how these additional conditions relate to the homological obstructions to liftings. 

We note that related Maxwell--Cremona-type results of Erickson and Lin~\cite{ericklin}  concern self-stresses and reciprocal diagrams on
flat tori, rather than polyhedral liftings.

A further future research area concerns structures with finite point group symmetry. Understanding not only the dimension of the space of self-stresses, but also their symmetry types, has important applications in engineering, for example in gridshell design (see e.g.~\cite{MiMaScBa,ScMiMaBa}). 
In \cite{CoLoSc}, equivariant
cosheaves were used to decompose self-stresses and reciprocal diagrams of
bar-joint frameworks with finite point group symmetry into components corresponding to the irreducible representations of the point group.   We expect that the same approach will lead to a symmetry-adapted decomposition of the corresponding polyhedral liftings. A further step would be
to extend such a symmetry-adapted Maxwell--Cremona correspondence to
the frames considered here.
In the periodic setting, this further suggests studying phase-periodic
stresses and their corresponding phase-periodic liftings, with the phases corresponding to unitary characters of the translation group.

\section*{Acknowledgements}

Bernd Schulze and Ben Smith were supported by the Leverhulme Trust
Research Project Grant ``Extending Rigidity and Graphic Statics:
Moments and Shears'' (RPG-2025-315).
We thank Cameron Millar and Allan McRobie for helpful discussions.

\paragraph{AI disclosure:} The bulk of this work was carried out before AI tools became widely available. 
Claude Opus 5.5 pointed out the quick proof of Lemma~\ref{lem:loop-complex-contractible}.
AI was also used to check and polish some parts of the manuscript.

\bibliographystyle{abbrv}
\bibliography{references}

\end{document}